\documentclass[11pt,a4paper]{article}

\usepackage[T1]{fontenc}
\usepackage[utf8]{inputenc}
\usepackage{lmodern}
\usepackage{microtype}
\usepackage[a4paper,margin=2.5cm]{geometry}
\usepackage{amsmath,amssymb,mathtools}
\usepackage{booktabs}
\usepackage{graphicx}
\usepackage{enumitem}
\usepackage{array}
\usepackage{xcolor}
\usepackage{tikz}
\usetikzlibrary{positioning,arrows.meta,shapes.geometric,calc}
\usepackage{algorithm}
\usepackage[noend]{algpseudocode}
\usepackage[authoryear,round]{natbib}
\usepackage[colorlinks=true,linkcolor=blue!50!black,citecolor=blue!50!black,urlcolor=blue!50!black]{hyperref}


\newcommand{\proc}[1]{\textsc{#1}}
\newcommand{\SwapDescent}{\proc{SwapDescent}\ensuremath{_{N_1}}}
\DeclarePairedDelimiter{\ceil}{\lceil}{\rceil}

\DeclareMathOperator*{\argmax}{arg\,max}
\algnewcommand{\IfThen}[2]{\State \algorithmicif\ #1\ \algorithmicthen\ #2}
\algnewcommand{\IfThenElse}[3]{\State \algorithmicif\ #1\ \algorithmicthen\ #2\ \algorithmicelse\ #3}
\algnewcommand{\ForAllDo}[2]{\State \algorithmicforall\ #1\ \algorithmicdo\ #2}
\providecommand{\doi}[1]{\href{https://doi.org/#1}{doi:\nolinkurl{#1}}}

\hypersetup{pdftitle={Threshold clique search within GRASP and VNS for the conditional p-dispersion problem},pdfauthor={Luka Mili\'c, Dragan Uro\v{s}evi\'c}}

\title{Threshold clique search within GRASP and VNS\\ for the conditional $p$-dispersion problem}
\author{Luka Mili\'c\textsuperscript{1} \qquad Dragan Uro\v{s}evi\'c\textsuperscript{1,2}\\[2mm]
  \small\textsuperscript{1}School of Computing, Union University, Belgrade, Serbia\\
  \small\textsuperscript{2}Mathematical Institute of the Serbian Academy of Sciences and Arts, Belgrade, Serbia}
\date{}

\begin{document}
\maketitle

\begin{abstract}
We present a new algorithm for the conditional $p$-dispersion problem (c-pDP), in which $q$ vertices are already selected and $p$ more must be chosen so that the smallest distance between selected vertices is maximized.
The problem is NP-hard, and the best exact algorithm is slow on large instances.
The only metaheuristic, Greedy Randomized Adaptive Search Procedure (GRASP) with Evolutionary Reactive Path Relinking (EvRPR), is faster but gives no proof of optimality.
Our algorithm uses GRASP, General Variable Neighborhood Search (GVNS), an exact test with a small budget, and a new mechanism for escaping stagnation, Target-Threshold Clique Search (TTCS).
TTCS searches for a better solution as a clique in the threshold graph, whose vertices are the candidates farther than the current best value from all already selected vertices, and whose edges connect candidates farther apart than the current best value.
It uses tabu search from several starts at different swap distances from the incumbent.
TTCS finds improvements that GVNS reaches much less often.
On the same machine, our algorithm is significantly faster than GRASP with EvRPR, despite using one thread against its 40, and is better on almost a quarter of the instances and worse on less than 1\%.
It proves optimality on more than a third of the instances, on 7 of them for the first time, as far as we know.
\end{abstract}


\section{Introduction}\label{sec:intro}

In this paper, we study the conditional $p$-dispersion problem (c-pDP), in which there are already selected (fixed) vertices that need to be part of the solution (formally defined in Section~\ref{sec:problem}).
It is a variant of the $p$-dispersion problem (pDP), in which $p$ vertices are chosen so that the smallest distance between any two of them is as large as possible \citep{kuby1987,erkut1990}.
At first glance, this does not seem hard, but for a set of 1600 vertices, checking all choices of five of them using brute force takes a day.
Then, on the same set, checking all choices of ten vertices the same way would require about a billion years.
Therefore, exhaustive search is not a feasible approach.
\citet{erkut1990} shows that the problem is NP-hard by reducing the clique problem to pDP, which means that, unless P~=~NP, there is no polynomial-time exact algorithm for it.

In practice, the $p$-dispersion problem arises whenever objects should be far away from each other.
For example, antennas need to be placed apart because they would otherwise interfere \citep{pisinger2006}.
In the literature, there are other applications mentioned, such as the placement of storefronts of the same franchise \citep{kuby1987,erkut1990} and diverse data selection \citep{moumoulidou2021}.
\citet{sanchezoro2025} put their algorithm into practice by using it for the expansion of a firm.

The variant with already selected vertices is defined by \citet{erkut1990}, but \citet{cherkesly2021} later, independently, name it c-pDP and present the first exact algorithm for large instances.
On certain large instances, that algorithm runs for several hours, and sometimes even reaches the limit of one day without solving to optimality.
In time-sensitive situations it is important to quickly get any solution, optimal or not, so \citet{sanchezoro2025} introduce their heuristic algorithm that uses Greedy Randomized Adaptive Search Procedure (GRASP) with Evolutionary Reactive Path Relinking (EvRPR).
They solve the problem much faster, but without a proof of optimality.
We present a new algorithm that is more than an order of magnitude faster than GRASP with EvRPR, while noticeably improving solution quality.

Our algorithm combines GRASP and General Variable Neighborhood Search (GVNS) with two components that search for a better solution as a clique in a threshold graph (Section~\ref{sec:problem}).
The first one is an exact test: after every improvement of our solution to a value $z$, the algorithm checks, with a limited budget, whether the threshold graph contains a clique of size $p$, that is, whether a solution of value at least $z+1$ exists.
If such a clique is found, we get a better solution.
If the search finishes within the budget without finding one, the incumbent is optimal, so we end the search.
If the budget is spent first, nothing is concluded and the search continues.
The budget is purposefully small, so the test does not increase the running time of the complete algorithm (Section~\ref{sec:results}), but even so, it proves optimality on 38.6\% of the instances.

The second component is Target-Threshold Clique Search (TTCS), which is activated when our search stagnates.
After stagnation, the improvements found by TTCS differ from the incumbent, on average, in about half of the non-fixed selected vertices.
But the distance is not enough by itself: GVNS does not find better solutions nearly as often from the same perturbed starts.
Additional GRASP and GVNS time does not compensate for the lack of TTCS either (Section~\ref{sec:results}).
TTCS does not optimize the objective function, but searches for a feasible solution at threshold $z+1$.
Using tabu search, it minimizes conflicts (pairs of non-fixed selected vertices closer than $z+1$ and non-fixed selected vertices closer than $z+1$ to some fixed vertex) starting from the incumbent and several of its perturbed copies, which run in parallel.
Our algorithm is deterministic: for a given instance and seed, the result does not depend on the number of threads.
We call our algorithm GVNS-TTCS for brevity.

The main contributions of this paper are:
\begin{enumerate}[label=(\roman*)]
  \item a hybrid algorithm for c-pDP that combines GRASP and GVNS with an exact threshold test based on clique search;
  \item TTCS, a mechanism for escaping stagnation that applies the known idea of clique search at a threshold \citep{dellacroce2009} inside GRASP and GVNS: only at threshold $z+1$, using a known tabu search for fixed-size cliques, from the incumbent and its perturbed copies.
      We experimentally show that after stagnation, TTCS finds improvements much more frequently than both GVNS from the same starts and GVNS with the same time, but it does not work well on its own, without the main loop;
  \item an experimental comparison on 860 instances, in which GVNS-TTCS is 33 times faster than GRASP with EvRPR (geometric mean, one thread against 40 on the same machine), better on 209, equal on 645 and worse on 6 instances, as well as an ablation that shows the importance of each component.
\end{enumerate}

The rest of our paper is organized as follows: In Section~\ref{sec:problem} we formally describe the problem.
Section~\ref{sec:related} is about previous methods for c-pDP and the work that our paper is based on.
We describe our method in Section~\ref{sec:algorithm} and show the results and comparison in Section~\ref{sec:results}.
And finally, we conclude in Section~\ref{sec:conclusion}.

\section{Problem formulation}\label{sec:problem}

Fundamentally, the goal of the $p$-dispersion problem is to select $p$ vertices from a complete undirected weighted graph $G = (V, E)$ so that the minimum distance between any two selected vertices is as large as possible.
Each edge $\{i, j\} \in E$ has a weight $d_{ij} = d_{ji} \ge 0$, that is, the distance between vertices $i$ and $j$.
A solution is a set $S$ of $p$ selected vertices, and the objective function $f(S)$ is the minimum distance between any two vertices from $S$, so pDP is defined as:
\begin{equation}\label{eq:objective}
  \max_{S \subseteq V,\ |S| = p} f(S), \qquad f(S) = \min_{i,j \in S,\ i \neq j} d_{ij}.
\end{equation}
The search space has $\binom{n}{p}$ elements, where $n = |V|$, which makes exhaustive search impractical for large $n$.

The conditional $p$-dispersion problem extends this setting with an initially fixed set $Q \subseteq V$ of vertices that need to be part of the result.
Then, $R = V \setminus Q$ is the set of candidates, and a solution is a set $P \subseteq R$ of $p$ vertices.
This shrinks the search space down to $\binom{n-q}{p}$, where $q = |Q|$, but it also changes the objective function.
There are three types of edges: ones that connect two vertices from $Q$, ones that connect two from $R$, and ones that connect $Q$ and $R$.
The value of a solution is $f(P \cup Q)$ from \eqref{eq:objective}, and according to the edge types we can write it as
\begin{equation}\label{eq:objective-cpdp}
  f(P \cup Q) = \min\Bigl\{\, d(Q,Q),\ \min_{v \in P} d(v,Q),\ \min_{u,v \in P,\ u \neq v} d_{uv} \Bigr\},
\end{equation}
where $d(v,Q) = \min_{q \in Q} d_{vq}$, and $d(Q,Q) = \min_{q,q' \in Q,\ q \neq q'} d_{qq'}$ is a constant upper bound on the value.
Henceforth, we denote it by $f(P)$ for brevity.
The notation $Q$, $R$, $P$ and $f(P)$ is taken from \citet{sanchezoro2025}.
If we have a solution with value $z$, then vertices that are closer to $Q$ than $z$ cannot be part of a better solution.
Then we can make a set of active candidates $A$ by discarding such vertices.
This elimination was already used by \citet{erkut1990}, and the following distance adjustment is taken from \citet{cherkesly2021}.
Formula
\begin{equation}\label{eq:reduced}
  D'(i,j) = \min\{\, d_{ij},\ d(i,Q),\ d(j,Q),\ d(Q,Q) \,\}
\end{equation}
gives us a reduced graph and reduces c-pDP to pDP.
Because pDP is a special case of c-pDP where $q = 0$, c-pDP is also NP-hard \citep{erkut1990}.

Because the optimum is always equal to some $d_{ij}$, and distances in our c-pDP instances are integers, the next possible value better than $z$ is simply $z+1$.
In our method we construct a threshold graph $G_t = (V_t, E_t)$, where $t = z+1$ and
\begin{equation}\label{eq:gt}
  V_t = \{\, v \in R : d(v,Q) \ge t \,\}, \qquad
  E_t = \{\, \{i,j\} \subseteq V_t : i \neq j,\ d_{ij} \ge t \,\}.
\end{equation}
For $t \le d(Q,Q)$, a solution of value at least $t$ exists if and only if $G_t$ contains a clique of size $p$.
For pDP, this equivalence is due to \citet{erkut1990}, and for c-pDP it follows directly from the definition of $G_t$. $G_t$ can also be obtained from the reduced graph by removing the edges with $D'(i,j) < t$.
This way, all vertices closer to $Q$ than $t$ stay isolated, and for $t > d(Q,Q)$ the graph does not have a single edge.

Because many solutions have the same value of the objective function (Section~\ref{sec:related}), they are additionally compared by their distance profile.
The profile $\pi(P)$ is a vector of all distances between vertices from $P \cup Q$ (pairs $Q$--$Q$, $P$--$P$ and $P$--$Q$), sorted in non-decreasing order:
\begin{equation}\label{eq:profile}
  \pi(P) = (\pi_1, \pi_2, \dots, \pi_M), \qquad \pi_1 \le \pi_2 \le \dots \le \pi_M, \qquad M = \binom{p+q}{2},
\end{equation}
where $\pi_1, \dots, \pi_M$ are the distances $d_{ij}$ of all pairs $\{i, j\} \subseteq P \cup Q$.
A solution $P$ is better than $P'$ if $\pi(P)$ is lexicographically greater than $\pi(P')$.
The first element of the profile is $f(P)$, so this comparison never gives an advantage to a solution of lower value.
The $Q$--$Q$ distances are the same for all solutions and they do not influence the comparison.
Vertices from $P$ that are at distance $f(P)$ from $Q$ or from some other vertex from $P$ are called bottleneck vertices, and their set is denoted by $B(P)$.

\section{Related work}\label{sec:related}

\citet{kuby1987} formulates the $p$-dispersion problem as a model for locating objects and gives its mixed-integer programming (MIP) formulation.
\citet{erkut1990} describes the $p$-dispersion extension with already fixed vertices, which he formally defines and calls the \emph{$p$-anti-center dispersion problem}, develops two exact branch-and-bound algorithms specialized for pDP and introduces a heuristic for the lower bound.
\citet{cherkesly2021} later introduce this extension, independently, as c-pDP.
For the extension, \citet{erkut1990} already discards candidates that are closer than the heuristic lower bound to a fixed vertex.
Following the same rule, \citet{cherkesly2021} and our algorithm also exploit the reduction.
We go a step further by reducing the graph each time we improve our solution.
Among later exact methods, \citet{sayah2017} propose a new MIP model that, combined with bounds on the optimal distance and valid inequalities, exactly solves instances with up to $n = 900$ vertices.
For a given threshold, \citet{sayyady2016} check if the graph whose edges connect only pairs that are closer than the threshold has an independent set of size $p$.
They choose the threshold using binary search.
That graph is the complement of our $G_t$, so their search is equivalent to finding a $p$-clique in $G_t$.
\citet{contardo2020} proposes a decremental clustering algorithm that was, at the time, the best method for instances with small $p$.
It groups vertices into clusters and for the distance between two clusters, it takes the largest distance between their vertices, so the problem on clusters gives an upper bound.
Clusters are divided until the solution on clusters is also a solution of the original problem.

For the $p$-dispersion problem (also known as the MaxMin diversity problem, MMDP), the best-known heuristics are GRASP with Path Relinking \citep{resende2010} and tabu search \citep{porumbel2011}.
In an experimental comparison shown in a review by \citet{marti2022}, the best heuristic is DropAdd-TS \citep{porumbel2011}, with the second being GRASP with Path Relinking \citep{resende2010}, far behind.
Variable Neighborhood Search (VNS) was used for related dispersion problems: basic VNS for the minimum differential dispersion problem \citep{mladenovic2016} and GVNS for the Max-Mean diversity problem \citep{brimberg2017}.

\citet{cherkesly2021} propose the first exact algorithm for c-pDP designed for large instances.
The novelty is the reduction of c-pDP to pDP using a distance adjustment (Section~\ref{sec:problem}) and the use of the previously mentioned decremental clustering algorithm to solve the obtained pDP.
\citet{sanchezoro2025} propose, as far as we know, the first metaheuristic for c-pDP: GRASP with Evolutionary Reactive Path Relinking (EvRPR), which chooses interior Path Relinking when two solutions are sufficiently different, and exterior Path Relinking when they are similar.
These two algorithms are the most relevant to this paper, because we will compare our algorithm against them.

For the MaxMin objective function, the value depends only on the closest pair, so many solutions have the same value, which means that the search does not have a direction \citep{resende2010,dellacroce2009,sanchezoro2025}.
Previous work solves that with secondary criteria.
\citet{kuby1987} already chooses among optimal solutions the one with the largest sum of distances, and suggests maximizing the second smallest distance as well.
\citet{resende2010} accept swaps in local search that do not change the objective function if they decrease the number of bottleneck vertices.
\citet{porumbel2011}, among the solutions with an equal objective function value, choose the one with the highest sum of distances (the maximum diversity problem, MDP, as a secondary objective).
\citet{saboonchi2014} add to VNS, after local search, a step that, without reducing the objective function, increases other small distances.
We compare the solutions with the same value lexicographically by the distance profile (Section~\ref{sec:problem}), and use that comparison in the local search, in Variable Neighborhood Descent (VND) and when accepting a new solution.
This is similar to the criterion of \citet{resende2010} and to lexicographic bottleneck problems \citep{burkard1991}.

Deciding whether a solution of value at least $t$ exists is equivalent to searching for a $p$-clique in a threshold graph \citep{erkut1990,pisinger2006,sayah2017}.
Standard exact algorithms for finding a clique are based on branch-and-bound with bounds from greedy coloring \citep{tomita2003}, which we base our exact test on.
For heuristic search, \citet{friden1989} propose a tabu search that looks for an independent set of fixed size by minimizing the number of edges inside the selected set.
The same principle, fixing the target size and minimizing the number of conflicts, is found in graph coloring as well \citep{hertz1987} and in clique search in AMTS \citep{wu2013}.
A clique in $G_t$ is an independent set in the complement of $G_t$, so our TTCS is essentially this principle applied to the threshold graph complement.
\citet{dellacroce2009} base their whole heuristic method for MMDP on this equivalence, and surpass the best algorithms of the time.
They sort all distances and, with binary search, search for the largest threshold for which a maximum clique heuristic \citep{grosso2008} finds a $p$-clique.
Because a heuristic result is not a proof, they check the optimality using an exact algorithm \citep{ostergard2002} and confirm it on all $n = 100$ instances and most of the $n = 250$ ones.
\citet{porumbel2011} later achieve comparable quality using a simpler tabu search.
Our TTCS uses the same principle, but in a different way (Section~\ref{sec:algorithm}).

To conclude, exact methods for c-pDP prove optimality with enough time.
Heuristics, on the other hand, are faster but lack the guarantee of optimality.
Our work combines the two approaches: the metaheuristic guides the search, and the clique-based test turns improvements into proofs of optimality.

\section{Algorithm}\label{sec:algorithm}

\begin{figure}[tbp]
\centering
\begin{tikzpicture}[
    font=\small,
    node distance=4mm and 7mm,
    box/.style={draw, rounded corners=2pt, align=center, minimum width=36mm, minimum height=6.5mm, inner sep=2pt},
    side/.style={draw, rounded corners=2pt, align=center, inner sep=3pt},
    dec/.style={draw, diamond, aspect=3.2, inner sep=0.5pt, align=center},
    flow/.style={-{Stealth[length=1.8mm]}},
    imp/.style={-{Stealth[length=1.8mm]}, dashed},
    lab/.style={font=\footnotesize, inner sep=1.5pt}]
  \node[box] (mgs) {\proc{MultiGreedyStart}};
  \node[box, below=of mgs] (grasp) {\proc{GRASP}$(A,\alpha)$,\\ \SwapDescent};
  \node[box, below=of grasp] (gvns) {\proc{GVNS}$(P)$};
  \node[dec, below=of gvns] (stag) {stagnation?};
  \node[box, below=of stag] (ttcs) {\proc{TTCS}$(A,P^*,t,K)$};
  \node[box, below=of ttcs, minimum width=0pt] (stop) {return $P^*$};
  \node[side, right=of gvns] (exact) {higher $f(P^*)$:\\ reduce $A$,\\ \proc{ExactTest}};
  \draw[flow] (mgs) -- (grasp);
  \draw[flow] (grasp) -- (gvns);
  \draw[flow] (gvns) -- (stag);
  \draw[flow] (stag) -- node[lab, right=1pt] {yes} (ttcs);
  \draw[flow] (ttcs) -- node[lab, right=1pt] {failure} (stop);
  \coordinate (loop) at ($(grasp.west)+(-10mm,0)$);
  \draw[flow] (stag.west) -- node[lab, above] {no} (stag.west -| loop) |- (grasp.west);
  \draw (ttcs.west) -- node[lab, above] {success} (ttcs.west -| loop) -- (stag.west -| loop);
  \draw[dashed] (mgs.east) -| (grasp.east -| exact.north);
  \draw[imp] (grasp.east) -| (exact.north);
  \draw[imp] (gvns.east) -- (exact.west);
  \draw[imp] (ttcs.east) -| (exact.south);
  \draw[flow] (exact.east) -- ++(4mm,0) |- node[lab, below, pos=0.75] {NO: optimal} (stop.east);
\end{tikzpicture}
\caption{Overview of the algorithm.
  Solid arrows show the main loop of Algorithm~\ref{alg:main}.
  Dashed arrows show where a new incumbent can be found.
  After every strict improvement of $P^*$, the active candidate set $A$ is reduced and \proc{ExactTest} is run.
  The algorithm also stops when $f(P^*) = d(Q,Q)$ or after 500 iterations of the main loop.
  The diagram was drawn with the assistance of Claude (Anthropic).}\label{fig:overview}
\end{figure}
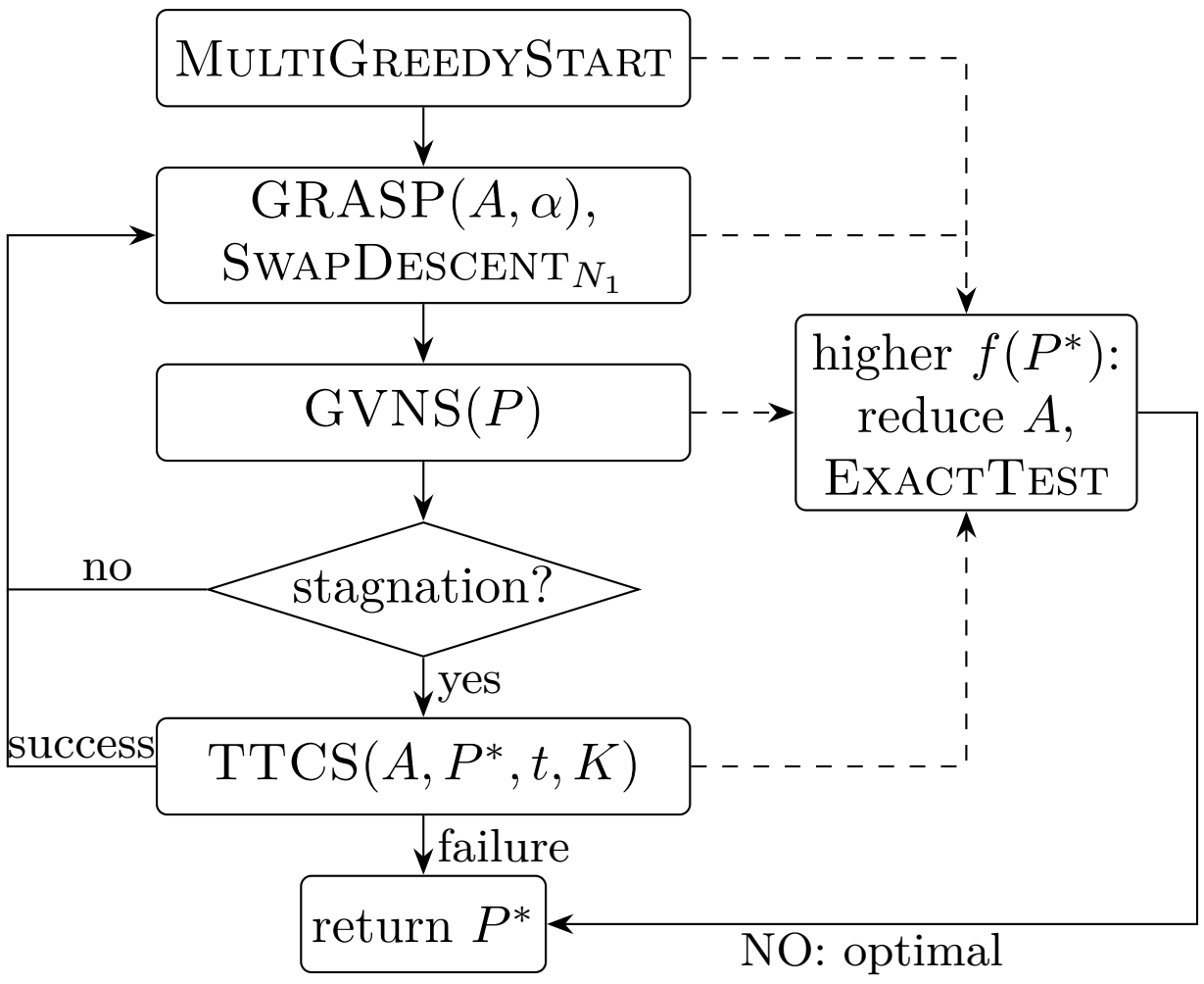

This section describes our algorithm in detail.
We will not discuss input parsing, since the code is publicly available.
Algorithm~\ref{alg:main} (Figure~\ref{fig:overview}) consists of a quick greedy search from multiple starting points, the main loop and the mechanism for escaping stagnation (TTCS).
Before entering the main loop and each following time the value of the incumbent $P^*$ (the best solution found) strictly increases, the algorithm reduces the active candidate set and triggers the exact test.
The algorithm terminates when the exact test proves optimality, the value of the solution reaches $d(Q,Q)$, TTCS does not find a better solution, or the main loop reaches 500 iterations.
The rest of this section describes the algorithm piece by piece.

\begin{algorithm}[tbp]
\caption{Main algorithm}\label{alg:main}
\begin{algorithmic}[1]
  \State $P^* \gets \proc{MultiGreedyStart}()$
  \State $A \gets \{\, v \in R : d(v,Q) \ge f(P^*) \,\}$
  \State \proc{ExactTest}()
  \State $i \gets 0$, $s \gets 0$
  \While{$i < 500$ \textbf{and} $P^*$ is not proven optimal}
    \State $i \gets i + 1$, $P_0 \gets P^*$
    \State $P \gets \SwapDescent(\proc{GRASP}(A,\alpha))$
    \IfThen{$\proc{Accept}(P)$}{$P \gets P^*$}
    \State $\proc{GVNS}(P)$
    \IfThenElse{$P^* \neq P_0$}{$s \gets 0$}{$s \gets s + 1$}
    \If{$s \ge \max(25, 2p)$}
      \State $P \gets \proc{TTCS}(A, P^*, f(P^*)+1, K)$
      \IfThen{\proc{TTCS} failed}{\Return $P^*$}
      \State $\proc{Accept}(P)$, $s \gets 0$
    \EndIf
  \EndWhile
  \State \Return $P^*$
\end{algorithmic}
\end{algorithm}

\subsection{\texorpdfstring{\proc{MultiGreedyStart}()}{MultiGreedyStart()}}\label{subsec:multigreedy}

The goal of this function is to find a good solution as quickly as possible so we can reduce the active candidate set as much as possible.
We define the separation of a vertex as
\begin{equation}\label{eq:g}
  g(v) = \min\Bigl\{\, d(v,Q),\ \min_{u \in P} d_{vu} \,\Bigr\}.
\end{equation}
We take $\max(2, \ceil{\sqrt{p}})$ starting vertices so that each subsequent one is separated from $Q$ and the other starting vertices the most.
For each starting vertex we choose $p-1$ additional vertices that are separated the most, one by one.
The first start gives the same solution as the greedy heuristic used by \citet{cherkesly2021}.
The choice of starting vertices and additional ones is similar to the greedy heuristic GMM \citep{ravi1994}.
Finally, we choose the solution with the best profile.

\subsection{\texorpdfstring{\proc{ExactTest}()}{ExactTest()}}\label{subsec:exacttest}

This procedure is responsible for all of our proofs of optimality.
It takes the value $z$ of the incumbent and constructs a threshold graph $G_t$ ($t = z+1$), in which it searches for a $p$-clique.
This process is repeated until the outcome is NO or UNKNOWN.
If the outcome is YES, the process repeats with the new incumbent.
The outcome NO means that $G_t$ has no clique of size $p$, so no solution of value at least $t$ exists and the incumbent is optimal.
UNKNOWN tells us that the budget is spent or that the threshold graph has more than 5000 vertices.
Every iteration has its own budget, measured as the number of search-tree nodes and colored vertices plus the number of 64-bit words processed in bitset operations, so the outcome does not depend on the hardware.
Building the threshold graph is not counted.
The total over all iterations in one call cannot exceed a shared budget.
Finally, if we have found a better solution, we reduce the active candidate set once again.
The $p$-clique search is a branch-and-bound in the style of the MCQ algorithm \citep{tomita2003}.
Threshold search was proposed by \citet{erkut1990} and developed into complete exact methods by \citet{pisinger2006} and \citet{sayyady2016}, while \citet{sayah2017} use it as a baseline for their MIP model.
\citet{dellacroce2009} perform a single exact test at the threshold above the value found by their heuristic, which corresponds to our outcome NO.
In our algorithm, the test is repeated after every improvement, with a small budget, and the outcome YES gives a better solution from which the search continues.

\subsection{\texorpdfstring{\SwapDescent(\proc{GRASP}$(A,\alpha)$)}{SwapDescent N1(GRASP(A, alpha))}}\label{subsec:swapgrasp}

This component also quickly finds a high-quality solution that GVNS later further improves, but, unlike \proc{MultiGreedyStart}, here we have an element of randomness, which makes our solutions more diverse.

\subsubsection{\texorpdfstring{\proc{GRASP}$(A,\alpha)$}{GRASP(A, alpha)}}\label{subsubsec:grasp}

This is a classic GRASP construction \citep{feo1995}, so we only give a brief explanation.
For each candidate $v \in A \setminus P$ we calculate the separation the same way as in \proc{MultiGreedyStart} \eqref{eq:g}, where $P$ is a partial solution.
In every step we construct a restricted candidate list (RCL) from vertices whose separation is sufficiently close to the largest one:
\begin{equation*}
  \mathrm{RCL} = \{\, v \in A \setminus P : g(v) \ge g_{\max} - \alpha\,(g_{\max} - g_{\min}) \,\},
\end{equation*}
as in \citet{sanchezoro2025}, and from it we choose one vertex uniformly at random, which becomes part of the solution.
After choosing a vertex, we update the separations of the remaining candidates and repeat the process until we have chosen $p$ vertices.
The solution constructed in this way goes into the local search.
The parameter $\alpha$ decides how greedy the process is: $\alpha = 0$ means that it is completely greedy, while $\alpha = 1$ means that it is completely random.
We use $\alpha = 0.2$, chosen experimentally.
Algorithm~\ref{alg:grasp} illustrates the whole process.

\begin{algorithm}[tbp]
\caption{\proc{GRASP}$(A,\alpha)$}\label{alg:grasp}
\begin{algorithmic}[1]
  \State $P \gets \emptyset$
  \ForAllDo{$v \in A$}{$g(v) \gets d(v,Q)$}
  \While{$|P| < p$}
    \State $g_{\max} \gets \max_{v \in A \setminus P} g(v)$
    \State $g_{\min} \gets \min_{v \in A \setminus P} g(v)$
    \State $\gamma \gets g_{\max} - \alpha\,(g_{\max} - g_{\min})$
    \State $\mathrm{RCL} \gets \{\, v \in A \setminus P : g(v) \ge \gamma \,\}$
    \State choose $c \in \mathrm{RCL}$ uniformly at random
    \State $P \gets P \cup \{c\}$
    \ForAllDo{$v \in A \setminus P$}{$g(v) \gets \min(g(v), d_{vc})$}
  \EndWhile
  \State \Return $P$
\end{algorithmic}
\end{algorithm}

\subsubsection{\texorpdfstring{\SwapDescent}{SwapDescent N1}}\label{subsubsec:swapdescent}

This method starts from the GRASP solution and brings it to a local optimum.
It uses a local search in neighborhood $N_1$ (defined formally in Section~\ref{subsec:gvns}), where we take out only vertices that are part of the bottleneck, because we cannot increase the objective function by swapping the others.
We insert only vertices that are separated from $Q$ and all other selected vertices by at least the value of the current solution.
When we reach a local optimum, we return the current solution.
The same restriction, discarding only bottleneck vertices, is used by \citet{erkut1990}, \citet{resende2010} and \citet{sanchezoro2025}.
Unlike \citet{sanchezoro2025}, who insert only vertices at a distance greater than $z$, we also allow a distance of exactly $z$, because we accept moves that improve the profile and the descent is best-improvement.

\subsection{\texorpdfstring{\proc{Accept}$(P)$}{Accept(P)}}\label{subsec:accept}

We compare the new solution with the incumbent.
If the new one has a strictly greater value, we accept it, reduce the active candidate set again and trigger the exact test.
If it has the same value but a better profile, it also becomes the incumbent, but without the reduction and the test, because they depend only on the value of the objective function.
We count such an acceptance as progress, so the stagnation counter resets to zero (plateau reset).
\proc{Accept} updates $P^*$ itself and returns whether $P$ was accepted.
Because the exact test can find an even better solution, $P^*$ can be better than $P$ after an accepted call, so the caller continues from $P^*$ ($P \gets P^*$ in Algorithms~\ref{alg:main} and~\ref{alg:gvns}).

\subsection{\texorpdfstring{\proc{GVNS}$(P)$}{GVNS(P)}}\label{subsec:gvns}

GVNS \citep{hansen2010} is a variant of VNS \citep{mladenovic1997} in which VND is used instead of a regular local search.
This is the core of our solver and it contributes the most to the quality (Section~\ref{sec:results}).
It takes the result of \SwapDescent(\proc{GRASP}$(A,\alpha)$) as a starting point, except when \proc{ExactTest} finds a better solution.
Variable Neighborhood Descent intensifies the search, while \proc{Shake} diversifies it and tries to reach other basins of attraction.
Algorithm~\ref{alg:gvns} illustrates the general flow of this method.
Our GVNS differs from the version described by \citet{hansen2010} in three small but important details.
Firstly, we use only one cycle per start (a single pass over $k = 1, \dots, k_{\max}$), because GRASP already diversifies the solutions.
Secondly, we use our lexicographic comparison described in Section~\ref{sec:problem}.
Finally, our \proc{Shake} must always discard at least one bottleneck vertex.

\begin{algorithm}[tbp]
\caption{\proc{GVNS}$(P)$}\label{alg:gvns}
\begin{algorithmic}[1]
  \State $k_{\max} \gets \min(p, \max(6, \ceil{0.3p}))$
  \State $P \gets \proc{VND}(P)$ \label{ln:gvns-vnd1}
  \IfThen{$\proc{Accept}(P)$}{$P \gets P^*$}
  \State $k \gets 1$
  \While{$k \le k_{\max}$}
    \State $P' \gets \proc{VND}(\proc{Shake}(P, k))$
    \If{$P'$ is better than $P$}
      \State $P \gets P'$, $k \gets 1$
      \IfThen{$\proc{Accept}(P)$}{$P \gets P^*$}
    \Else
      \State $k \gets k + 1$
    \EndIf
  \EndWhile
\end{algorithmic}
\end{algorithm}

We define three neighborhoods that VND searches. Let $z = f(P)$.
\begin{equation*}
  N_1(P) = \{\, (P \setminus \{u\}) \cup \{v\} : u \in B(P),\ v \in A \setminus P,\ d(v,Q) \ge z,\ d_{vj} \ge z\ \ \forall j \in P \,\}.
\end{equation*}
This is the same neighborhood as described in \SwapDescent.
\begin{equation*}
  N_2(P) = \{\, (P \setminus \{u\}) \cup \{v\} : u \in P,\ v \in A \setminus P,\ d(v,Q) \ge z,\ d_{vj} \ge z\ \ \forall j \in P \setminus \{u\} \,\}.
\end{equation*}
$N_2(P)$ is a superset of $N_1(P)$: the discarded vertex does not need to be a bottleneck, and the inserted vertex must be separated by at least $z$ only from the vertices that remain in the solution.
\begin{equation*}
  N_3(P) = \{\, (P \setminus \{u,w\}) \cup \{v_1,v_2\} : u \in B(P),\ w \in P \setminus \{u\},\ v_1,v_2 \in A \setminus P \,\}.
\end{equation*}

\subsubsection{\texorpdfstring{\proc{VND}$(P)$}{VND(P)}}\label{subsubsec:vnd}

Variable Neighborhood Descent brings the current solution to, or close to, a local optimum.
First it descends to an $N_1$ local optimum, then to an $N_2$ local optimum, and if neither descent finds an improvement, it does an $N_3$ descent that does not guarantee local optimality.
If any descent improves our solution, we start from the beginning, with the $N_1$ descent.
In the first call (line~\ref{ln:gvns-vnd1}, Algorithm~\ref{alg:gvns}) we skip the $N_1$ descent if \proc{ExactTest} did not find a better solution, since the solution has already gone through the $N_1$ descent in \SwapDescent.

The $N_3$ descent is constrained: in each round we consider a random sample of at most 64 pairs of exiting vertices, each containing at least one bottleneck vertex.
For each pair, the two new vertices are chosen greedily, one by one, instead of searching all pairs of entering vertices.
Naturally, we accept the best solution and terminate the search after $p$ rounds or when no pair in the sample gives an improvement (Algorithm~\ref{alg:n3}).

\begin{algorithm}[tbp]
\caption{Constrained $N_3$ descent}\label{alg:n3}
\begin{algorithmic}[1]
  \For{$r = 1, \dots, p$}
    \State $\mathcal{Z} \gets$ up to 64 random $\{u, w\} \subseteq P$, $u \in B(P)$
    \State $P' \gets P$
    \ForAll{$\{u, w\} \in \mathcal{Z}$}
      \State $P_0 \gets P \setminus \{u, w\}$
      \State $v_1 \gets \argmax_{v \in A \setminus P} f(P_0 \cup \{v\})$
      \State $v_2 \gets \argmax_{v \in A \setminus (P \cup \{v_1\})} f(P_0 \cup \{v_1, v\})$
      \If{$P_0 \cup \{v_1, v_2\}$ is better than $P'$}
        \State $P' \gets P_0 \cup \{v_1, v_2\}$
      \EndIf
    \EndFor
    \IfThen{$P' = P$}{\Return $P$}
    \State $P \gets P'$
  \EndFor
  \State \Return $P$
\end{algorithmic}
\end{algorithm}

\subsubsection{\texorpdfstring{\proc{Shake}$(P,k)$}{Shake(P, k)}}\label{subsubsec:shake}

By discarding one bottleneck vertex and $k-1$ additional random vertices, we keep the good structure of the solution.
By inserting $k$ new vertices chosen uniformly at random from $A \setminus P$, we try to enter a new basin, preferably one with a better local optimum.
It is important that at least one bottleneck vertex is discarded.
Otherwise, VND would often return to the starting solution.
We do not discard all of the bottleneck vertices: \citet{saboonchi2014} report that in their preliminary tests, a shake that discards only bottleneck vertices performs worse than a shake that discards random vertices.
That is also why the other $k-1$ vertices are randomly selected.
The largest shake size $k_{\max} = \min\bigl(p, \max(6, \ceil{0.3p})\bigr)$ was experimentally chosen so that it scales with $p$.

\subsection{\texorpdfstring{\proc{TTCS}$(A,P^*,t,K)$}{TTCS(A, P*, t, K)}}\label{subsec:ttcs}

After a certain number of iterations, GVNS fails to find a better solution, and because of that we introduce Target-Threshold Clique Search, which is what distinguishes our algorithm from other VNS-based methods.
TTCS is triggered only when the main loop stagnates, that is, when $\max(25, 2p)$ consecutive iterations fail to improve the incumbent in either value or profile.
TTCS does not explicitly try to improve the objective function: it answers the same question as \proc{ExactTest}, namely whether there is a solution of value at least $t = z+1$, where $z = f(P^*)$.
The difference is that \proc{ExactTest} answers exactly, but only when the threshold graph is small enough and while the remaining budget is still sufficient.
TTCS answers heuristically and without constraints on the graph size.

For a solution $P$ we define the number of conflicts
\begin{equation}\label{eq:conflicts}
  c_t(P) = \bigl\lvert \{\, i \in P : d(i,Q) < t \,\} \bigr\rvert + \bigl\lvert \{\, \{i,j\} \subseteq P : d_{ij} < t \,\} \bigr\rvert,
\end{equation}
that is, the number of vertices closer than $t$ to $Q$ plus the number of pairs closer than $t$ to each other.
The first term can be non-zero only because of vertices from $P^*$, since all new vertices are chosen from $V_t = \{\, v \in A : d(v,Q) \ge t \,\}$.
The solution has a value of at least $t$ if and only if $c_t(P) = 0$, which is equivalent to $P$ being a $p$-clique in the threshold graph $G_t$ (Section~\ref{sec:problem}).
As stated in Section~\ref{sec:related}, many solutions have the same objective function value.
GVNS solves that by comparing profiles, so it is natural to wonder why TTCS does not do the same.
Profile comparison penalizes the closest pair the most, so a solution with one pair much closer than $z$ is worse than one with a couple of pairs separated by exactly $z$.
For $c_t$, all pairs closer than $t$ are equally bad, so the first solution would be better than the second one, because it could be resolved with only one swap.
That is why TTCS minimizes $c_t(P)$ instead of maximizing $f(P)$, and also accepts swaps that increase the number of conflicts.
That way, it can traverse solutions that are worse than $P^*$, while VND accepts only moves that improve the value or the profile.
In Section~\ref{sec:results} we compare it with GVNS from the same starts.

The search starts from $K = 15$ starting solutions.
The first one is $P^*$, and the rest are its copies in which part of the vertices is randomly swapped with vertices from $V_t$ (perturbation).
The size $m_j$ of the perturbation (the number of swapped vertices, i.e., the swap distance from $P^*$) increases linearly from 20\% to 80\% of $p$, but is never smaller than 4, so each start covers a space further from $P^*$ than the previous one.
Each starting solution has its own budget of $25 \cdot 10^{6}$ distance evaluations.
All TTCS calls in one run share a budget of $240 \cdot 10^{6} \cdot K$ evaluations, so if the remaining budget is not big enough, fewer starts are run.
Each starting solution works independently and in parallel, each with its own random number generator, which keeps the result deterministic.
Among the successful starts, the one with the smallest index wins.
Consequently, the result does not depend on the number of threads.
Algorithm~\ref{alg:ttcs} illustrates the process.

\begin{algorithm}[tbp]
\caption{\proc{TTCS}$(A,P^*,t,K)$}\label{alg:ttcs}
\begin{algorithmic}[1]
  \State $V_t \gets \{\, v \in A : d(v,Q) \ge t \,\}$
  \IfThen{$t > d(Q,Q)$ \textbf{or} $|V_t| < p$}{\Return failure}
  \State $P_1 \gets P^*$
  \For{$j = 2, \dots, K$}
    \State $P_j \gets P^*$ with $m_j$ random swaps from $V_t$
  \EndFor
  \ForAll{starts $P_j$ within the budget}
    \State $P_j \gets \proc{TabuSearch}(P_j, t)$
  \EndFor
  \If{$c_t(P_j) = 0$ for some $j$}
    \State \Return $P_j$ with the smallest such $j$
  \EndIf
  \State \Return failure
\end{algorithmic}
\end{algorithm}

If TTCS finds a solution without conflicts, it is passed to \proc{Accept}$(P)$, which reduces the active candidate set and triggers \proc{ExactTest}.
The stagnation counter resets and the main loop continues.
If all starts fail, the algorithm terminates.
A failure of TTCS does not prove optimality, because the search is not exhaustive.

\subsubsection{\texorpdfstring{\proc{TabuSearch}$(P,t)$}{TabuSearch(P, t)}}\label{subsubsec:tabu}

This is a tabu search for a clique of fixed size, along the lines of STABULUS \citep{friden1989} and AMTS \citep{wu2013}: the size of the set is always $p$, and we minimize the number of conflicts.
In every move, we randomly choose a vertex among the vertices with the most conflicts and discard it.
We insert the vertex that would bring the number of conflicts to a minimum, and if there are multiple such vertices, we choose the one with the greater $g(v)$ \eqref{eq:g}, and then at random.
New vertices are chosen from a shortlist of $\max(512, 32p)$ vertices from $V_t$ with the fewest conflicts with respect to our current solution, to avoid scanning all of $V_t$ in every move.
The swap is performed even when it increases the number of conflicts, so that the search can leave a local minimum.
The discarded vertex can come back only $\max(2, \ceil{\sqrt{p}})$ moves after it was discarded, unless its return resolves all conflicts or there are no other candidates.
If $\max(8, 2p)$ moves do not reduce the smallest number of conflicts reached so far, the shortlist is rebuilt.
In addition, at every second rebuild, we swap up to 4 random vertices with random vertices from $V_t$ and clear the tabu list.
The search stops when there are no conflicts left or when the budget is spent.

TTCS differs from the method of \citet{dellacroce2009}, who use the same clique equivalence, in three respects.
Firstly, TTCS is part of a larger algorithm (on average 0.65 calls per run).
Secondly, TTCS checks only $z+1$ instead of using binary search for determining the threshold.
Finally, the heuristic used by \citet{dellacroce2009} keeps a clique and tries to extend it to size $p$, while TTCS always keeps exactly $p$ vertices and reduces the number of conflicts.
Moreover, TTCS works on much larger graphs (tens of thousands of vertices, compared with at most 500) and accounts for the set $Q$.

\section{Results}\label{sec:results}

\subsection{Experimental setup}\label{subsec:setup}

We implemented our algorithm using C++20 and compiled it with GCC 16.1.0 with flags \texttt{-O3 -DNDEBUG -flto=auto}.
For building, we used CMake 4.4.0 and Ninja.
All local experiments were executed on Windows 11, Intel Core Ultra 7 255HX, 32~GB RAM.
The algorithm has deterministic criteria for termination, so a time limit was not used.
All reported times are search times and do not include loading instances and calculating the distance matrices, for both GVNS-TTCS and GRASP with EvRPR.
The longest search time on any instance was 48.8~s (8 threads).
Like GRASP with EvRPR, GVNS-TTCS stores a distance matrix of size $n \times n$ (4 bytes per element), so the largest instance (\texttt{sra104815-p20-q5}, $n = 77{,}288$) requires around 24~GB of memory.
All instances were executed on seeds 1--30 on 8 threads and on seed 1309 on both 8 and 1 thread.
Only one run was executed at a time.
The GRASP with EvRPR code was executed on 40 threads (on a processor with 20 hardware threads) because that was the default.
The tables and Figure~\ref{fig:times} are computed by scripts written with the assistance of Claude (Anthropic).

\subsection{Instances}\label{subsec:instances}

The instances we use for testing are the same ones that previous methods use.
The ones with $p \le 20$ are from \citet{cherkesly2021} and are used by \citet{sanchezoro2025} as well.
Instances with $p > 20$ are introduced by \citet{sanchezoro2025}.
All are based on 40 traveling salesman problem (TSP) instances.
For each one of the 40, 16 instances are created, each having a different combination of $p, q \in \{5, 10, 15, 20\}$ ($p_{\mathrm{small}}$).
For 36 of them, for a total of 220 instances, $p$ is taken from $\{25, 30\}$ ($p_{\mathrm{large}}$).
All instances, the ones received from \citet{sanchezoro2025} and the ones generated by us, were reduced by the \citet{cherkesly2021} elimination.
They contain only $Q$ and the candidates that are left after the elimination stated in Section~\ref{sec:problem}, so $n$ ranges from 22 to 77,288.
The reduction does not change the outcome of our algorithm, because our algorithm removes all those candidates itself after the first greedy solution, so the rest of the search is the same.
The time differs only in the initial greedy phase, which is negligible.

We received $p_{\mathrm{small}}$ instances from \citet{sanchezoro2025} for 37 families (all except \texttt{ch71009}, \texttt{pla85900} and \texttt{sra104815}).
Because the process of creating those instances is explained in \citet{cherkesly2021}, we regenerated these instances ourselves in a more compact format.
We confirmed that they give the same distance matrices as the ones we received, except for \texttt{brd14051} and \texttt{d18512}, whose received files do not match these instances.
In the same way, we generated the families \texttt{ch71009}, \texttt{pla85900} and \texttt{sra104815} and all 220 $p_{\mathrm{large}}$ instances, which we did not receive.
Our solver computes distances in double precision, so on 0.093\% of pairs they differ by 1 from the original matrices.
On seed 1309, the values of all our solutions are the same under the original single-precision rule.
On all instances with a proof of optimality, the threshold graph under the original rule is a subgraph of ours, so the proofs also hold for the original matrices.

The received files for the families \texttt{brd14051} and \texttt{d18512} are not consistent with the definition of these instances in \citet{cherkesly2021}.
In all 32 files, the number of fixed vertices is smaller than $q$: for $q = 5$, 10, 15 and 20, the files have 3, 6, 8 and 8 fixed vertices for \texttt{brd14051}, and 3, 6, 8 and 9 for \texttt{d18512}, respectively.
Additionally, the number of candidate vertices does not match the numbers from \citet{cherkesly2021}.
For example, the received \texttt{brd14051-p5-q5} file has 6277 candidates, and it should have only 641.
On precisely these two families \citet{sanchezoro2025} report all 17 of their new best-known values, which is consistent with them having been obtained on less constrained instances.

Because the set $Q$ is constructed in a greedy manner, a set $Q$ of smaller size is a subset of a larger $Q$, which means that for the same $p$, the optimum cannot increase with $|Q|$, and for the same $Q$ it cannot increase with $p$.
On 15 of those 17 instances, the reported values are larger than the optimum proven by our \proc{ExactTest} on the same instance or on an instance with $p' \le p$ and $q' \le q$.
For example, for \texttt{d18512-p5-q5} the reported value is 2540, and the optimum is 2258.
For \texttt{brd14051-p5-q20} and \texttt{d18512-p5-q20}, the reported values are larger than the upper bounds $d(Q,Q)$.
The values of the exact algorithm for these families are equal to our best values on all 32 instances, and on 15 of them our \proc{ExactTest} also proves optimality.
We do not compare GVNS-TTCS with the reported GRASP with EvRPR results on \texttt{brd14051} and \texttt{d18512} because of these discrepancies, and on \texttt{sra104815} because they did not use it, so the comparison with the published results for $p_{\mathrm{small}}$ consists of 592 instances.

\subsection{Parameter tuning}\label{subsec:tuning}

Initially, we tuned the parameters by hand.
Then we tried using irace \citep{lopezibanez2016} with the cost $\%\mathrm{gap} + 0.05 \cdot t/t_{\mathrm{ref}}$ on 220 instances with $p > 20$.
On those instances the gap was almost always 0, so irace mostly optimized time and chose a configuration with only two TTCS starts.
On our validation set, such a small number of starts did not perform well, so we continued adjusting by hand.
The validation set consists of 179 instances on which an earlier version of our algorithm had a gap greater than 0 at least once or TTCS succeeded at least once.
All instances used for tuning are part of the benchmark, and the same configuration is used on all instances.
Table~\ref{tab:config} lists the final configuration.

\begin{table}
\centering
\caption{Final parameter configuration.}\label{tab:config}
\small
\setlength{\tabcolsep}{4pt}
\begin{tabular}{@{}lll@{}}
\toprule
Component & Parameter & Value \\
\midrule
Main loop & maximum number of iterations & 500 \\
 & stagnation threshold (iterations without improvement) & $\max(25, 2p)$ \\
\addlinespace
\proc{MultiGreedyStart} & number of starting vertices & $\max(2, \ceil{\sqrt{p}})$ \\
\addlinespace
\proc{GRASP} & $\alpha$ & 0.2 \\
\addlinespace
\proc{GVNS} & largest shake size $k_{\max}$ & $\min(p, \max(6, \ceil{0.3p}))$ \\
 & $N_3$: pairs of exiting vertices per round / rounds & 64 / $p$ \\
\addlinespace
\proc{ExactTest} & budget per iteration / per call (see Section~\ref{subsec:exacttest}) & $15 \cdot 10^{6}$ / $45 \cdot 10^{6}$ \\
 & largest threshold graph & 5000 vertices \\
\addlinespace
TTCS & number of starts $K$ & 15 \\
 & perturbation size & $0.2p$ to $0.8p$, at least 4 \\
 & budget per start (distance evaluations) & $25 \cdot 10^{6}$ \\
 & shared budget per run & $240 \cdot 10^{6} \cdot K$ \\
\addlinespace
\proc{TabuSearch} & shortlist size & $\max(512, 32p)$ \\
 & tabu tenure (moves) & $\max(2, \ceil{\sqrt{p}})$ \\
 & shortlist rebuild after moves without improvement & $\max(8, 2p)$ \\
 & perturbation at every second rebuild & 4 vertices \\
\bottomrule
\end{tabular}
\end{table}

\subsection{Comparison with the exact algorithm and GRASP with EvRPR}\label{subsec:comparison}

The reported results for \texttt{brd14051} and \texttt{d18512} are not comparable, for \texttt{sra104815} they do not exist, and the reported times were measured on a different machine.
Therefore, we ran the original GRASP with EvRPR code on our machine, on all 860 instances, using seed 1309 from their code.
The code was unchanged except for an input adapter for our instance format and time measurement.
We found that the results on $p_{\mathrm{large}}$ differ from the published ones (Table~\ref{tab:published-vs-local}).
GRASP with EvRPR is not deterministic, so a single run can differ from the published one.
This does not explain the difference, however.
On $p_{\mathrm{large}}$, the local run gives a worse value than the published one on 122 of the 220 instances and a better one on none (sign test, p-value $= 3.8 \times 10^{-37}$).
On the 592 instances with $p \le 20$, it is better on 46 and worse on 48 (p-value $= 0.92$).

We present three different comparisons with GVNS-TTCS: with the exact algorithm (each run compared independently on 30 seeds), with the reported GRASP with EvRPR results (GVNS-TTCS uses best-of-30) and with GRASP with EvRPR, where both algorithms use a single seed 1309.
For $p_{\mathrm{large}}$, \citet{sanchezoro2025} report only aggregated results, so we obtained the per-instance values and times of both GRASP with EvRPR and the exact algorithm from the authors.
GVNS-TTCS is better than the exact algorithm on 118 out of 220 $p_{\mathrm{large}}$ instances and proves optimality on 7 of them.
These values of the exact algorithm are not proven optima: in the per-instance data we received, the corresponding runs took between 0.6 and 1093~s (median 33~s), far below the one-day limit used by \citet{cherkesly2021}.
We do not know why the runs stopped earlier, so we treat these values as the best found by the exact algorithm, not as optima.

We note that two of the obtained values of the exact algorithm are not attainable on our instances.
For \texttt{d18512-p25-q20} the value is 1021, and for \texttt{d18512-p20-q20} the exact algorithm proves an optimum of 1000 (the optimum cannot increase with $p$ for the same $Q$).
For \texttt{d18512-p30-q20} the value is 916, which is less than 1000, so monotonicity does not exclude it.
We ran \proc{ExactTest} without a budget limit on that instance and found that the threshold graph $G_{916}$ does not have a clique of size 30, so no solution of value at least 916 exists.
The same test gives the value of 1000 on \texttt{d18512-p20-q20}, the same as the exact algorithm.
Because we do not have access to the code of the exact algorithm, we cannot determine where the problem lies, so we keep \texttt{d18512-p25-q20} and \texttt{d18512-p30-q20} in the comparison.
Consequently, GVNS-TTCS is worse in all 30 runs on both instances (942 against 1021 and 888 against 916).
Our values match the GRASP with EvRPR values obtained from the authors.
These two instances account for 60 of the 132 losses on $p_{\mathrm{large}}$ (out of 6600 runs) and for the only 2 best-of-30 losses.

To better illustrate our results and compare them with previous methods, we introduce the following metrics:
\begin{description}\setlength{\itemsep}{0pt}\setlength{\parsep}{0pt}
  \item[$T$ (s)] average time spent in the solver, in seconds
  \item[\%gap] difference from the exact algorithm in percent, $100\,(z_{\mathrm{ex}} - z)/z_{\mathrm{ex}}$, where $z$ is the value of the solution and $z_{\mathrm{ex}}$ the value of the exact algorithm (a negative \%gap means that the solution is better)
  \item[Ratio] time ratio $t_{\mathrm{EvRPR}} / t_{\mathrm{ours}}$, geometric mean over instances
  \item[Proofs] number of proven optima
  \item[Proofs (\%)] share of runs with a proof
  \item[Dev] deviation from the best-known value (BKS) found by any of the compared algorithms, in percent (Dev$_b$, Dev$_a$ and Dev$_w$ for the best, average and worst run)
  \item[\#Best] number of instances on which the algorithm reaches the BKS
  \item[better / equal / worse] number of instances (in Table~\ref{tab:precision}, share of runs) with a better, equal and worse solution
  \item[p-value] two-sided sign test on the pairs of solutions that differ
\end{description}

Like \citet{sanchezoro2025}, we report $p \le 20$ and $p > 20$ separately.
Table~\ref{tab:precision} shows the accuracy and precision of GVNS-TTCS compared to the exact algorithm.
We do not report time here because the machines differ.
The results confirm the correlation between $p$ and \%gap that is noticed in previous methods.
The average deviation is close to the best one, so most of our runs reach the BKS.

\begin{table}
\centering
\caption{Accuracy and precision compared with the exact algorithm (30 runs per instance, seeds 1--30).
  Inst.\ with worse is the number of instances with at least one worse run.}\label{tab:precision}
\small
\setlength{\tabcolsep}{4pt}
\begin{tabular}{@{}lrrrrrrrr@{}}
\toprule
& & & \multicolumn{3}{c}{Runs (\%)} & & & \\
\cmidrule(lr){4-6}
$p$ & Inst. & Runs & better & equal & worse & Inst. with worse & \%gap & Proofs (\%) \\
\midrule
\multicolumn{9}{@{}l}{\emph{$p \le 20$ ($p_{\mathrm{small}}$)}} \\
5 & 160 & 4800 & 0.0 & 100.0 & 0.0 & 0 & 0.000 & 92.5 \\
10 & 160 & 4800 & 0.0 & 99.8 & 0.2 & 2 & 0.000 & 58.8 \\
15 & 160 & 4800 & 0.0 & 97.9 & 2.1 & 11 & 0.005 & 33.1 \\
20 & 160 & 4800 & 0.0 & 89.4 & 10.6 & 41 & 0.062 & 15.0 \\
\cmidrule(l){2-9}
total & 640 & 19200 & 0.0 & 96.8 & 3.2 & 54 & 0.017 & 49.8 \\
\addlinespace
\multicolumn{9}{@{}l}{\emph{$p > 20$ ($p_{\mathrm{large}}$)}} \\
25 & 114 & 3420 & 45.5 & 52.3 & 2.2 & 9 & $-$0.392 & 7.0 \\
30 & 106 & 3180 & 54.5 & 43.7 & 1.8 & 7 & $-$0.737 & 4.7 \\
\cmidrule(l){2-9}
total & 220 & 6600 & 49.8 & 48.2 & 2.0 & 16 & $-$0.558 & 5.9 \\
\bottomrule
\end{tabular}
\end{table}

Compared with the reported GRASP with EvRPR results and the exact algorithm (Table~\ref{tab:best}), our best-of-30 solution has an order of magnitude smaller Dev than GRASP with EvRPR on $p_{\mathrm{small}}$, but it loses on $p_{\mathrm{large}}$.
This was, besides the 17 best-known values reported on the two families with inconsistent files, one of the reasons for the local GRASP with EvRPR runs.

\begin{table}
\centering
\caption{Our best-of-30 solution and the average of 30 runs compared with the results of GRASP with EvRPR and the exact algorithm.}\label{tab:best}
\small
\begin{tabular}{@{}lrrrrrrrr@{}}
\toprule
& & \multicolumn{2}{c}{Exact} & \multicolumn{2}{c}{GRASP with EvRPR} & \multicolumn{3}{c}{GVNS-TTCS} \\
\cmidrule(lr){3-4} \cmidrule(lr){5-6} \cmidrule(l){7-9}
$p$ & Inst. & Dev & \#Best & Dev & \#Best & Dev$_b$ & \#Best & Dev$_a$ \\
\midrule
\multicolumn{9}{@{}l}{\emph{$p \le 20$ ($p_{\mathrm{small}}$): 592 instances, reported values}} \\
5 & 148 & 0.000 & 148 & 0.000 & 148 & 0.000 & 148 & 0.000 \\
10 & 148 & 0.000 & 148 & 0.045 & 139 & 0.000 & 148 & 0.000 \\
15 & 148 & 0.000 & 148 & 0.085 & 126 & 0.000 & 148 & 0.004 \\
20 & 148 & 0.000 & 148 & 0.460 & 85 & 0.007 & 145 & 0.059 \\
\cmidrule(l){2-9}
total & 592 & 0.000 & 592 & 0.148 & 498 & 0.002 & 589 & 0.016 \\
\addlinespace
\multicolumn{9}{@{}l}{\emph{$p > 20$ ($p_{\mathrm{large}}$): 220 instances, values obtained from the authors}} \\
25 & 114 & 0.487 & 58 & 0.068 & 113 & 0.068 & 112 & 0.104 \\
30 & 106 & 0.828 & 41 & 0.029 & 105 & 0.040 & 100 & 0.112 \\
\cmidrule(l){2-9}
total & 220 & 0.651 & 99 & 0.049 & 218 & 0.055 & 212 & 0.108 \\
\bottomrule
\end{tabular}
\end{table}

\begin{figure}[tbp]
\centering
\includegraphics[width=0.62\textwidth]{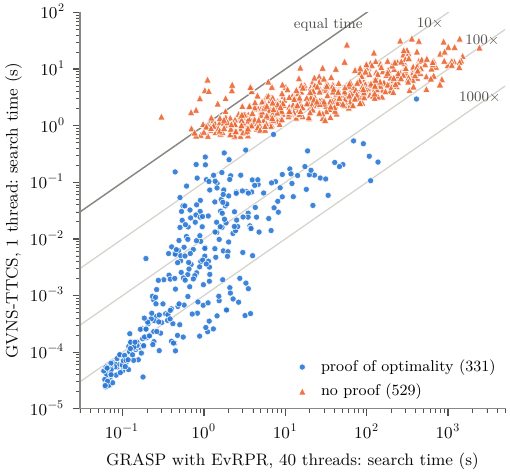}
\caption{Search time per instance on the same machine (seed 1309): GVNS-TTCS on one thread and GRASP with EvRPR on 40 threads.
  Below the ``equal time'' line, GVNS-TTCS is faster.
  The gray lines mark 10, 100 and 1000 times shorter time.
  Of the 331 runs that end with a proof of optimality, 329 finish in less than 0.6~s.
  The runs without a proof end when TTCS fails.}\label{fig:times}
\end{figure}

On seed 1309, GVNS-TTCS is better than local GRASP with EvRPR on 24.3\% of the instances and worse on only 0.7\% (Table~\ref{tab:seed1309}).
Here we introduce time as a measure, because both algorithms run on the same machine.
The Ratio of 33.5 compares one thread of GVNS-TTCS with 40 threads of GRASP with EvRPR, so in total CPU time the difference is likely even larger.
Figure~\ref{fig:times} shows the times per instance.
GVNS-TTCS is slower on 17 instances, all without a proof of optimality and all but one with $p \le 10$.

\begin{table}
\centering
\caption{Comparison of GVNS-TTCS (1 thread) and GRASP with EvRPR (40 threads) on the same machine, seed 1309.}\label{tab:seed1309}
\small
\setlength{\tabcolsep}{4pt}
\begin{tabular}{@{}lrcrrrrrr@{}}
\toprule
& & & \multicolumn{2}{c}{\%gap} & \multicolumn{2}{c}{$T$ (s)} & & \\
\cmidrule(lr){4-5} \cmidrule(lr){6-7}
$p$ & Inst. & \shortstack{GVNS-TTCS:\\ better / equal / worse} & GVNS-TTCS & EvRPR & GVNS-TTCS & EvRPR & Ratio & Proofs \\
\midrule
5 & 160 & 0 / 160 / 0 & 0.000 & 0.000 & 0.30 & 0.48 & 277.8 & 148 \\
10 & 160 & 12 / 148 / 0 & 0.000 & 0.061 & 1.00 & 6.76 & 37.8 & 94 \\
15 & 160 & 23 / 136 / 1 & 0.004 & 0.126 & 1.94 & 48.16 & 21.8 & 52 \\
20 & 160 & 68 / 89 / 3 & 0.048 & 0.462 & 3.76 & 158.27 & 22.8 & 24 \\
25 & 114 & 53 / 60 / 1 & $-$0.397 & 0.103 & 4.69 & 107.87 & 12.8 & 8 \\
30 & 106 & 53 / 52 / 1 & $-$0.725 & $-$0.145 & 9.38 & 191.44 & 11.1 & 5 \\
\cmidrule(l){2-9}
$p \le 20$ & 640 & 103 / 533 / 4 & 0.013 & 0.162 & 1.75 & 53.42 & 47.8 & 318 \\
$p > 20$ & 220 & 106 / 112 / 2 & $-$0.555 & $-$0.016 & 6.95 & 148.13 & 12.0 & 13 \\
total & 860 & 209 / 645 / 6 & $-$0.132 & 0.116 & 3.08 & 77.65 & 33.5 & 331 \\
\bottomrule
\end{tabular}
\end{table}

\subsection{Ablation study}\label{subsec:ablation}

In Table~\ref{tab:ablation} we show the importance of each component on seeds 1--10.
The percentages are computed with respect to the best-known value, so they differ from those in Table~\ref{tab:precision}.
Without GVNS, the share of runs that reach the best-known value drops from 94.7\% to 70.2\%, the largest drop of all variants.
Without \proc{ExactTest}, the quality does not change significantly (better on 26 and worse on 31 instances, p-value $= 0.60$), but the running time is 3\% longer and there are no proofs of optimality.
The variant without the main loop consists of only \proc{MultiGreedyStart}, \proc{ExactTest} and TTCS, which repeats until failure.
This method is the closest (but not equivalent) to the method used by \citet{dellacroce2009}.
This variant reaches the best-known solution in 84.4\% of runs, compared to 94.7\% for the whole algorithm, and is worse on 188 instances while being better on 7.
Therefore, the threshold search is not enough on its own.
Combined with GRASP and GVNS, it gives much better results.

\begin{table}
\centering
\caption{Ablation study (seeds 1--10).
  Hit is the share of runs that reach the BKS (here the best value from all our runs and, for $p \le 20$, the value of the exact algorithm), and $T_{\mathrm{rel}}$ is the total time of the variant relative to the whole algorithm.
  In the comparison with the whole algorithm, each instance is represented by the average of its 10 runs.}\label{tab:ablation}
\footnotesize
\setlength{\tabcolsep}{4pt}
\begin{tabular}{@{}>{\raggedright\arraybackslash}p{4.9cm}rrcrrr@{}}
\toprule
& & & \multicolumn{2}{c}{Compared with the whole algorithm} & & \\
\cmidrule(lr){4-5}
Variant & Hit (\%) & Dev$_a$ & better / equal / worse & p-value & $T_{\mathrm{rel}}$ & Proofs (\%) \\
\midrule
whole algorithm & 94.7 & 0.026 & -- & -- & 1.00 & 38.6 \\
without TTCS & 91.9 & 0.046 & 0 / 770 / 90 & $1.6 \times 10^{-27}$ & 0.88 & 38.6 \\
TTCS with one start ($K = 1$) & 92.9 & 0.039 & 2 / 786 / 72 & $2.9 \times 10^{-19}$ & 0.92 & 38.6 \\
without plateau reset & 94.1 & 0.030 & 14 / 787 / 59 & $1.0 \times 10^{-7}$ & 0.77 & 38.6 \\
without \proc{ExactTest} & 94.4 & 0.026 & 26 / 803 / 31 & 0.60 & 1.03 & 0.0 \\
without GVNS (only GRASP and \SwapDescent) & 70.2 & 1.091 & 5 / 561 / 294 & $3.8 \times 10^{-80}$ & 0.27 & 38.1 \\
without GRASP (GVNS always from the incumbent) & 92.0 & 0.052 & 28 / 732 / 100 & $1.1 \times 10^{-10}$ & 0.46 & 38.6 \\
without TTCS, \proc{ExactTest} and plateau reset & 89.8 & 0.063 & 11 / 711 / 138 & $4.2 \times 10^{-29}$ & 0.69 & 0.0 \\
without the main loop (only TTCS until failure) & 84.4 & 0.128 & 7 / 665 / 188 & $7.9 \times 10^{-47}$ & 0.21 & 38.5 \\
\bottomrule
\end{tabular}
\end{table}

The variant without plateau reset accepts only strict improvements and does not reset the stagnation counter on profile improvement.
Profile comparison in local search and GVNS is unchanged.
This variant is worse on 59 and better on 14 instances.
It is worth mentioning that, on average, it performs 21\% fewer iterations of the main loop (32.8 compared to 41.6) and its running time is 23\% shorter, so part of the difference probably comes from that.

\subsection{TTCS and GVNS}\label{subsec:complement}

In this subsection, we compare TTCS with GVNS after the first stagnation (Table~\ref{tab:complement}).
This experiment is conducted on two groups of instances, selected from the ablation on seeds 1--10, and run on new seeds 101--105, so that the selection does not bias the results.
The first group consists of 90 instances where TTCS succeeded at least once in the ablation.
The other group is a control group with 47 instances where TTCS was triggered in the ablation but never succeeded, and the algorithm failed to reach the best-known value at least once.
All variants follow the same path up until the first stagnation, so we compare their outcomes after it pairwise.
In the first group, TTCS improves the solution in 26.3\% of runs, GVNS with the same time in 15.1\%, and GVNS from the same starts in only 14.6\% of runs.
In the paired comparison, TTCS succeeded in 50 runs where GVNS with the same time did not, while GVNS never succeeded where TTCS failed (McNemar, p-value $= 1.8 \times 10^{-15}$).
Against GVNS from the same starts, the ratio is 77 to 25 in favor of TTCS (p-value $= 2.5 \times 10^{-7}$), which shows that the difference comes from the threshold formulation, and not only from the distant starts.
The improvements found by TTCS are on average at swap distance $0.50p$ from the incumbent, and 66.9\% of them are farther than the largest shake size ($k_{\max}$).

In the control group, TTCS improves the solution after the first stagnation in only 1.7\% of runs, and GVNS with the same time in 4.3\%.
In the paired comparison, only GVNS improves the solution in 8 runs and only TTCS in 2 (McNemar, p-value $= 0.11$), so GVNS with the same time has a small advantage that is not statistically significant.
We do not run GVNS from the same starts on this group, because TTCS almost never succeeds there, so there is almost no TTCS success for it to explain.

\begin{table}
\centering
\caption{TTCS and GVNS after the first stagnation (seeds 101--105).
  Improves is the share of runs in which the final solution is better than the solution at the first stagnation, and only TTCS : only var.\ are the numbers of runs improved only by TTCS and only by the GVNS variant.}\label{tab:complement}
\small
\setlength{\tabcolsep}{4pt}
\begin{tabular}{@{}lrcrrcr@{}}
\toprule
& \multicolumn{3}{c}{\shortstack{TTCS succeeded at least once in the ablation\\(90 instances, 445 runs)}} & \multicolumn{3}{c}{\shortstack{Control group\\(47 instances, 235 runs)}} \\
\cmidrule(lr){2-4} \cmidrule(l){5-7}
Variant & \shortstack{Improves\\(\%)} & \shortstack{only TTCS :\\only var.} & p-value & \shortstack{Improves\\(\%)} & \shortstack{only TTCS :\\only var.} & p-value \\
\midrule
TTCS & 26.3 & -- & -- & 1.7 & -- & -- \\
GVNS, same time & 15.1 & 50 : 0 & $1.8 \times 10^{-15}$ & 4.3 & 2 : 8 & 0.11 \\
GVNS, same starts & 14.6 & 77 : 25 & $2.5 \times 10^{-7}$ & -- & -- & -- \\
\bottomrule
\end{tabular}
\end{table}

\section{Conclusion and future work}\label{sec:conclusion}

We have presented an algorithm for c-pDP that, on the same machine, outperforms GRASP with EvRPR, the current best heuristic for this problem, in both time and quality, and proves optimality on more than a third of the instances.

We introduced TTCS, a new mechanism for escaping stagnation, which minimizes the number of conflicts at threshold $z+1$, instead of optimizing the objective function.
Experiments show that its contribution does not come from distant starts only: GVNS from the same starts finds improvements much less often, and GVNS with the same time does not make up for TTCS either.
On the other hand, threshold search alone, without GRASP and GVNS, gives considerably worse results.
TTCS and GVNS therefore complement each other: GVNS is the core component of the algorithm, and TTCS pulls the search out of stagnation.
The exact test with a small budget does not slow down the algorithm, and it gives all of our proofs of optimality.
Accepting a solution with the same value but a better profile also improves the results, but part of that difference probably comes from the longer search.

Our algorithm also has limitations.
Like GRASP with EvRPR, it stores the whole distance matrix, and the largest instance we tested needs around 24~GB of memory.
Proofs of optimality are rare for large $p$ (15\% of runs for $p = 20$, and even fewer for $p > 20$), and when TTCS fails, the search terminates without a proof.

We made a minimal adaptation of our algorithm to solve the fair max-min diversity problem (FMMD).
Preliminary experiments suggest that a full adaptation could be competitive with the current state-of-the-art algorithm \citep{zheng2026}, which we leave for future work.
Furthermore, we plan to examine the usefulness of our algorithm for other problems with a MaxMin objective.

\section*{Code and data availability}

The source code of our algorithm for c-pDP, the 860 instances and the results of all c-pDP runs used in this paper are available at \url{https://github.com/luka4723/cpdp}.

\section*{Declaration of generative AI and AI-assisted technologies in the manuscript preparation process}

During the preparation of this work the authors used Claude (Anthropic) in order to assist with programming, improve the language of the text, rewrite some sentences, and check the statements about the cited works and the reported numbers.
After using this tool/service, the authors reviewed and edited the content as needed and take full responsibility for the content of the published article.

\bibliographystyle{plainnat}
\bibliography{references}

\clearpage
\appendix
\makeatletter
\def\fps@table{!h}
\makeatother
\renewcommand{\thetable}{A.\arabic{table}}
\renewcommand{\theHtable}{A.\arabic{table}}
\setcounter{table}{0}

\section*{Appendix A. Additional tables}

\begin{table}
\centering
\caption{Reported and locally obtained results of GRASP with EvRPR.
  Difference is the average difference between the local and the reported value (in percent), and Ratio is the geometric mean of the reported time divided by the local time.}\label{tab:published-vs-local}
\small
\begin{tabular}{@{}lrcrrrr@{}}
\toprule
& & & & \multicolumn{2}{c}{$T$ (s)} & \\
\cmidrule(lr){5-6}
$p$ & Inst. & Local: better / equal / worse & Difference (\%) & reported & local & Ratio \\
\midrule
5 & 148 & 0 / 148 / 0 & 0.000 & 0.2 & 0.5 & 0.09 \\
10 & 148 & 5 / 139 / 4 & $-$0.007 & 5.4 & 5.7 & 0.23 \\
15 & 148 & 11 / 125 / 12 & $-$0.047 & 34.4 & 40.5 & 0.50 \\
20 & 148 & 30 / 86 / 32 & $-$0.007 & 129.8 & 134.9 & 0.59 \\
25 & 114 & 0 / 56 / 58 & $-$0.526 & 221.0 & 107.9 & 2.43 \\
30 & 106 & 0 / 42 / 64 & $-$0.665 & 397.6 & 191.4 & 2.01 \\
\cmidrule(l){2-7}
$p \le 20$ & 592 & 46 / 498 / 48 & $-$0.015 & 42.5 & 45.4 & 0.28 \\
$p > 20$ & 220 & 0 / 98 / 122 & $-$0.593 & 306.1 & 148.1 & 2.22 \\
\bottomrule
\end{tabular}
\end{table}

\end{document}